\documentclass[11pt]{amsart}
\usepackage{amssymb}
\usepackage[margin=1.15in]{geometry}
\usepackage{tikz}
\usepackage{cite}
\usepackage[colorlinks=true,linkcolor=blue,citecolor=blue,urlcolor=blue]{hyperref}
\newtheorem{theorem}{Theorem}
\newtheorem{lemma}[theorem]{Lemma}
\newtheorem{proposition}[theorem]{Proposition}
\newtheorem{corollary}[theorem]{Corollary}
\newtheorem*{problem}{Problem}
\theoremstyle{remark}
\newtheorem{remark}[theorem]{Remark}

\newcommand{\N}{\mathrm{N}}
\newcommand{\C}{\mathcal{C}}
\newcommand{\BSG}{\mathrm{BSG}}
\newcommand{\PFG}{\mathrm{PFG}}
\newcommand{\AIauthor}{second}

\begin{document}

\title{Extremal cacti for the number of connected sets}

\author{Audace A. V. Dossou-Olory}
\address{Institut National de l'Eau, and Institut de Math\'ematiques et de Sciences Physiques, Dangbo,
Universit\'e d'Abomey-Calavi, B\'enin}
\email{audace@aims.ac.za, audace.dossouolory@uac.bj}

\author{Ahmed Alghafri}
\address{Independent researcher}
\email{ahmeddevfy@gmail.com}

\author{J. L\'eon Gnonlonfoun}
\address{\'Ecole Doctorale des Sciences, Technologies, Ing\'enierie et Math\'ematiques (ED-STIM), UNSTIM, Abomey,
B\'enin}
\email{gnonlonfounleon4@gmail.com}


\begin{abstract}
A connected set of a graph $G$ is a nonempty set of vertices that induces a connected subgraph, and $\N(G)$ is the
number of connected sets of $G$. A problem posed in 2022 asks for a characterisation of the graphs that minimise or
maximise $\N$ over all connected graphs with prescribed order $n$ and number of cycles $d>1$. We solve this problem
in the class of cacti, the connected graphs in which every edge belongs to at most one cycle. For all $n$ and $d$,
the minimum of $\N$ over the cacti with $n$ vertices and $d$ cycles is
$9\cdot 2^{d}-3d-8+\binom e2-4e+3e\,(2^{\lfloor d/2\rfloor}+2^{\lceil d/2\rceil})$, where $e=n-1-2d$, and it is attained only
by the path with $e$ edges whose two ends carry chains of $\lfloor d/2\rfloor$ and $\lceil d/2\rceil$ triangles. For
$d\ge1$ the maximum is $2^{n-1}+n-1+d$, attained only by the graph formed by $d$ triangles and $n-1-2d$ pendant edges
at a common vertex, except when $(n,d)$ is $(4,1)$ or $(5,1)$. These results refine and extend the known ones for
trees, unicyclic graphs and bicyclic graphs, and they settle the original problem for $d=2$. As a corollary, we
solve the problem for the cacti with $n$ vertices and at least, or at most, $d$ cycles. We also determine the
extremal graphs among all connected graphs with exactly three cycles; there the graph with the fewest connected sets
is no longer a cactus. The two extremal cacti are also the extremal cacti for the Wiener index, in the reverse order.
\end{abstract}

\maketitle

\section{Introduction}

Subgraphs of a graph $G$ are fundamental components which offer key insights into the intrinsic structure of $G$. For
example, they can serve to identify essential building blocks and to uncover the functional characteristics of
complex networks \cite{Milo}. All graphs considered in this paper are simple, undirected and finite. A
\emph{connected set} in a graph $G$ is a nonempty subset of vertices of $G$ that induces a connected subgraph of $G$.
For every graph $G$, we denote by $\N(G)$ the number of connected sets of $G$; this is also the number of connected
induced subgraphs of $G$.

\subsection{Why count connected sets?}
There are at least three reasons to study the parameter $\N$.

First, it is a natural counting problem with a history of two decades. When $G$ is a tree, the connected sets of $G$
are the vertex sets of its subtrees, so $\N(G)$ is the number of subtrees of $G$. This parameter seems to originate
in the work of Knudsen \cite{Knudsen}, who in 2003 bounded the time complexity of an alignment algorithm on
phylogenetic trees by the number of connected sets that contain a given vertex, and in the work of Sz\'ekely and
Wang \cite{SW1,SW2} of 2005. Since then the literature contains a substantial number of papers on the extreme
numbers of subtrees: trees with given degree sequence were considered in \cite{AMW,AWW2,ZZ,ZZGW}, trees with given
segment sequence in \cite{AWW1}, trees with given diameter in \cite{Chen}, trees with given eccentric sequence in
\cite{DD}, and many more.

Second, the number of connected sets governs the running time of some exact algorithms, namely of those that proceed
by dynamic programming over the connected vertex sets of the input graph. A well-known example is the algorithm of
Bj\"orklund, Husfeldt, Kaski and Koivisto for the travelling salesman problem in graphs of bounded degree
\cite{BHKK}, which rests on an upper bound on the number of connected sets of such graphs; this bound was later
sharpened by Kangas, Kaski, Korhonen and Koivisto \cite{KKKK}. The extreme values of $\N$ in a class of graphs
indicate the range of the running times of such methods on that class.

Third, $\N$ is linked to other well-studied invariants. It has been observed repeatedly that the graphs that minimise
the number of connected sets (or of subtrees) in a class are sometimes those that maximise the Wiener index, the sum of all
distances, and vice versa; see \cite{SW1,IJDM,XLL} and the references therein. Every new class in which both
extremal problems can be solved tests this ``negative correlation''.

\subsection{Known results and the problem}
It is well known (see \cite{SW1} and \cite{IJDM}) that among all connected graphs with $n$ vertices the path $P_n$ has
the fewest connected sets and the complete graph $K_n$ has the most. Every connected graph with $n$ vertices has at
least $n-1$ edges, with equality only for trees; among the trees, the path minimises and the star maximises $\N$
\cite{SW1}. A natural family after that of trees is the family of unicyclic graphs, the connected graphs with as many
edges as vertices. In \cite{IJDM} the unicyclic graphs with $n$ vertices that reach the extreme numbers of connected
sets were determined, among other things. Other restrictions were studied as well: unicyclic graphs with prescribed
girth, or girth and number of pendant vertices \cite{TJM}; graphs with given order and number of cut vertices or of
pendant vertices \cite{EJM,AD,CUT}; unicyclic graphs with a given number of cut vertices \cite{JCMCC}. One of the
questions at the end of \cite{IJDM} is the following (connected induced subgraphs correspond to our connected sets).

\begin{problem}
Can we find a constructive characterisation of the graphs extremising the number of connected induced subgraphs over
all connected graphs with prescribed order $n$ and number of cycles $d>1$? In general, this problem can appear out of
reach due to the various ways in which the cycles may intersect in the graph. However, special cases of bicyclic
graphs ($d=2$ or $3$) are still of interest.
\end{problem}

Here $d$ is the number of cycles of the graph: a bicyclic graph, that is, a connected graph with one edge more than
vertices, contains two or three cycles. The bicyclic graphs with the smallest and the largest number of connected
sets were determined in \cite{BIC}. The general problem is still open.

\subsection{Cacti}
In this paper we solve the problem in a class of graphs in which the number of cycles is arbitrary, but any two
cycles share at most one vertex. The investigation of this class was started by the third author. A \emph{cactus} is a connected graph in which every block is an edge or a cycle.
Equivalently, cacti are the connected graphs in which every edge belongs to at most one cycle. Cacti were first
considered, under the name of Husimi trees, in connection with problems of statistical mechanics \cite{HU}; the
numbers of cacti with $1,2,3,4,5,6,7,\dots$ vertices are $1,1,2,4,9,23,63,\dots$, see \cite{OEIS}. Trees are the cacti
without cycles, and unicyclic graphs are the cacti with one cycle. The \emph{cyclomatic number} of a connected graph
is its number of edges minus its number of vertices plus one; a cactus with $n$ vertices and $d$ cycles has $n-1+d$
edges, so for cacti the number of cycles is the cyclomatic number. We denote by $\C_{n,d}$ the set of all cacti with
$n$ vertices and $d$ cycles; it is nonempty if and only if $n\ge 2d+1$.

\begin{figure}[ht]
\centering
\begin{tikzpicture}[scale=0.85, v/.style={circle,draw,fill=black,inner sep=1.2pt}]
\foreach \x in {0,1,2,3,4,5,6,7} \node[v] (s\x) at (\x,0) {};
\foreach \x/\y in {0/1,1/2,2/3,3/4,4/5,5/6,6/7} \draw (s\x)--(s\y);
\foreach \x/\y in {0/1,1/2,5/6,6/7} {\node[v] (a\x) at (\x+0.5,0.8) {}; \draw (s\x)--(a\x)--(s\y);}
\node at (3.5,-0.6) {$\BSG(12,4)$};
\begin{scope}[xshift=11.2cm,yshift=0.35cm]
\node[v] (c) at (0,0) {};
\foreach \a in {20,65,110,155} {\node[v] (p\a) at (\a:1.25) {}; \node[v] (q\a) at (\a+25:1.25) {}; \draw (c)--(p\a)--(q\a)--(c);}
\foreach \a in {225,270,315} {\node[v] (l\a) at (\a:1.0) {}; \draw (c)--(l\a);}
\node at (0,-1.55) {$\PFG(12,4)$};
\end{scope}
\end{tikzpicture}
\caption{The two extremal cacti with $n=12$ vertices and $d=4$ cycles: the balanced saw graph, with
$\N=187$, and the pseudo friendship graph, with $\N=2^{11}+15=2063$.}
\label{fig:extremal}
\end{figure}
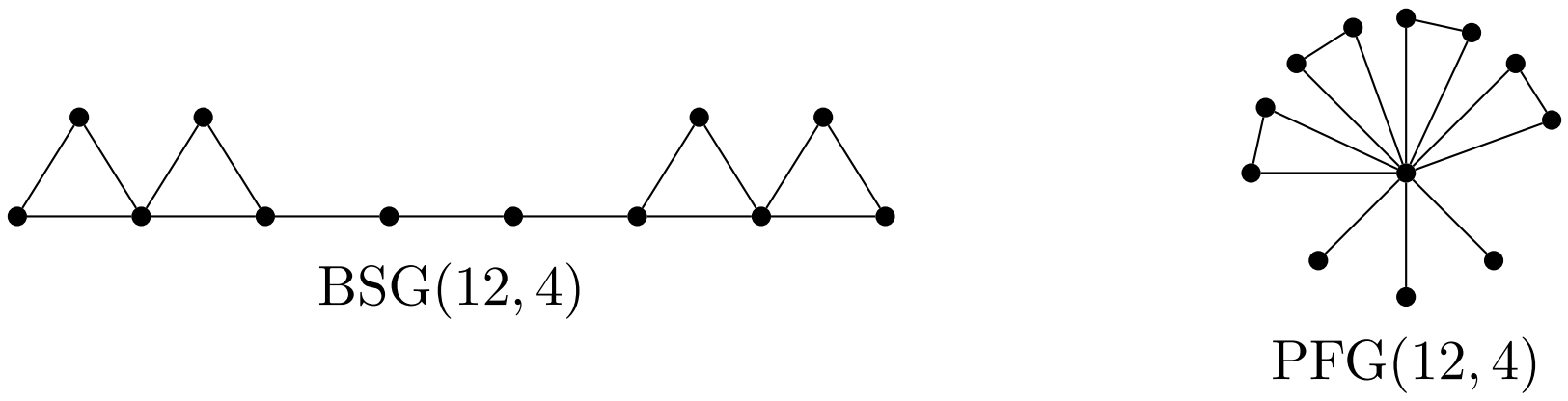

The class $\C_{n,d}$ is a classical setting for extremal problems, and for several invariants the extremal cacti are
known. Two graphs recur as extremal graphs (Figure~\ref{fig:extremal}); we use the names of \cite{KSSY}.
\begin{itemize}
\item The \emph{pseudo friendship graph} $\PFG(n,d)$ consists of $d$ triangles and $n-1-2d$ pendant edges that all
share one vertex.
\item The \emph{balanced saw graph} $\BSG(n,d)$ consists of a path with $e=n-1-2d$ edges and two chains of triangles,
with $\lfloor d/2\rfloor$ and $\lceil d/2\rceil$ triangles, attached at the two ends of the path, respectively. Here
a chain of
$k\ge1$ triangles is formed by triangles $T_1,\dots,T_k$ such that $T_i$ and $T_{i+1}$ share one vertex and no other
two of them meet; it is attached to the path at a vertex of $T_1$ that does not lie in $T_2$. A chain of $0$
triangles is a single vertex. (So for $e=0$ the graph is a chain of $d$ triangles, and for $d=0$ it is the path
$P_n$.)
\end{itemize}
The graph $\PFG(n,d)$ minimises the Wiener index on $\C_{n,d}$ \cite{LL}, and $\BSG(n,d)$ maximises it \cite{GLW}.
The cacti in $\C_{n,d}$ with the largest number of subtrees were determined in \cite{LXZWW}; the same paper
\cite{LXZWW} obtains analogous results for block graphs, and also for the number of connected subgraphs, which need
not be induced (for this parameter see also \cite{PP}). In each case the extremal cactus is again $\PFG(n,d)$.
A summary of these results is given in \cite[Theorems~16 and~17]{KSSY}, where it is also stated that $\BSG(n,d)$ has
the smallest number of subtrees. For the subpath number, on the other hand, the extremal cacti are different
\cite{KSSY}. Note that subtrees and connected subgraphs need not be induced; for graphs with cycles, the number
$\N$ of connected sets is a different parameter, and none of these results determines its extreme values.

\subsection{Main results}
Our two theorems determine the extreme values of $\N$ on $\C_{n,d}$ and all extremal graphs.

\begin{theorem}[minimum]\label{thm:min}
Let $n\ge2$, $0\le d\le (n-1)/2$ and $e=n-1-2d$. Every cactus $G$ with $n$ vertices and $d$ cycles satisfies
\[
\N(G)\ \ge\ \mu(n,d):=9\cdot 2^{d}-3d-8+\binom e2-4e+3e\left(2^{\lfloor d/2\rfloor}+2^{\lceil d/2\rceil}\right),
\]
with equality if and only if $G$ is the balanced saw graph $\BSG(n,d)$.
\end{theorem}

\begin{theorem}[maximum]\label{thm:max}
Let $d\ge1$, $n\ge 2d+1$ and $(n,d)\notin\{(4,1),(5,1)\}$. Every cactus $G$ with $n$ vertices and $d$ cycles satisfies
\[\N(G)\ \le\ 2^{n-1}+n-1+d,\]
with equality if and only if $G$ is the pseudo friendship graph $\PFG(n,d)$. For $(n,d)=(4,1)$ the maximum is $13$,
attained only by the cycle $C_4$. For $(n,d)=(5,1)$ the maximum is $21$, attained by exactly three graphs: the cycle
$C_5$, the cycle $C_4$ with a pendant edge, and $\PFG(5,1)$.
\end{theorem}

For $d=0$ these are the classical results on trees: $\mu(n,0)=\binom{n+1}2=\N(P_n)$, and the star has
$2^{n-1}+n-1$ connected sets \cite{SW1}. For $d=1$ we recover the results of \cite{IJDM} on unicyclic graphs:
$\mu(n,1)=(n^2+3n-4)/2$ is attained by the triangle with a pendant path \cite[Theorem~9]{IJDM}, the maximum is
$2^{n-1}+n$ for $n>5$ \cite[Theorem~10]{IJDM}, and the two exceptional pairs of Theorem~\ref{thm:max}, which are the
unicyclic cases $n=4$ and $n=5$, are also described in \cite{IJDM}. For $d=2$ we have $\mu(n,2)=(n+6)(n-1)/2$,
attained by the path with a triangle at each end; by \cite[Theorem~10]{BIC} this is the minimum over all bicyclic
graphs, cacti or not (for $n=5$ it is also attained by a bicyclic graph that is not a cactus), and by
\cite[Theorem~15]{BIC} the graph $\PFG(n,2)$ has the second largest number of connected sets among all bicyclic
graphs with $n\ge8$ vertices (the largest number is attained by a graph that is not a cactus). For $d\ge3$ the
results are new. Table~\ref{tab:min} lists the first values of $\mu(n,d)$.

\begin{table}[ht]
\centering\small
\begin{tabular}{c|rrrrrrrrrrrr}
$d\backslash n$ & 3 & 4 & 5 & 6 & 7 & 8 & 9 & 10 & 11 & 12 & 13 & 14\\\hline
0 & 6 & 10 & 15 & 21 & 28 & 36 & 45 & 55 & 66 & 78 & 91 & 105\\
1 & 7 & 12 & 18 & 25 & 33 & 42 & 52 & 63 & 75 & 88 & 102 & 117\\
2 &  &  & 22 & 30 & 39 & 49 & 60 & 72 & 85 & 99 & 114 & 130\\
3 &  &  &  &  & 55 & 69 & 84 & 100 & 117 & 135 & 154 & 174\\
4 &  &  &  &  &  &  & 124 & 144 & 165 & 187 & 210 & 234\\
5 &  &  &  &  &  &  &  &  & 265 & 297 & 330 & 364\\
6 &  &  &  &  &  &  &  &  &  &  & 550 & 594\\
\end{tabular}
\caption{The minimum $\mu(n,d)$ of $\N$ over the cacti with $n$ vertices and $d$ cycles.}
\label{tab:min}
\end{table}

Theorems~\ref{thm:min} and~\ref{thm:max} show that the negative correlation with the Wiener index holds for cacti in
a strong form: the cactus with the fewest connected sets is a cactus with the largest Wiener index, and the cactus
with the most connected sets is (apart from the two small cases) a cactus with the smallest Wiener index. In the two
small cases, the Wiener index does not separate the graphs either: $C_4$ and $\PFG(4,1)$ both have Wiener index $8$,
and $C_5$ and $\PFG(5,1)$ both have Wiener index $15$. The parameter $\N$ nevertheless differs from the number of
subtrees in finer respects; for example $C_4$ and the triangle with a pendant edge both have $16$ subtrees, but $13$
and $12$ connected sets.

Since a connected graph has exactly two cycles if and only if it is a cactus with two cycles, the case $d=2$ of our
theorems settles the problem above for $d=2$; see Section~\ref{sec:final}. There we also treat the case $d=3$
(Theorem~\ref{thm:three}): among the connected graphs with $n\ge4$ vertices and exactly three cycles, the graph with
the fewest connected sets is unique and it is not a cactus (it consists of $K_4$ minus an edge and a pendant path at
a vertex of degree two), while for $n\ge8$ the largest number of connected sets is attained by exactly two graphs, one
of which is $\PFG(n,3)$; for $n\le7$ the maximisers were found by computer (Remark~\ref{rem:smallthree}). So for
$d=2$ and $d=3$, the two values of $d$ that are mentioned in the problem, the extremal graphs among all connected
graphs with exactly $d$ cycles are now known. For every $d\ge3$ the cacti are no longer the minimisers among all
graphs with $d$ cycles (Proposition~\ref{prop:beyond}).

\subsection{The proofs}
The upper bound is proved with two simple operations: re-attaching branches until all blocks share one vertex, and
replacing a long cycle by a shorter cycle and a pendant edge (Section~\ref{sec:max}). The minimum needs more work
(Section~\ref{sec:min}). We show that in a minimiser (i) every cycle is a triangle, (ii) every cut vertex lies in
exactly two blocks, and (iii) no triangle contains three cut vertices; then the graph is a \emph{chain} of triangles
and bridges, and (iv) we determine the best chain. Points (i), (ii) and (iv) are exchange arguments. Point (iii) is the
heart of the proof: a triangle with three cut vertices is removed by reversing one of the chains hanging at it
(Lemma~\ref{lem:straight}); the direction of this operation matters, since the other natural ways of removing such a
triangle can increase the number of connected sets (Remark~\ref{rem:direction}). Section~\ref{sec:prelim} contains the
notation and the counting lemmas, and Section~\ref{sec:final} some consequences, remarks and open problems; there,
Theorem~\ref{thm:three} on the graphs with exactly three cycles is derived from Theorems~\ref{thm:min}
and~\ref{thm:max}, the results of \cite{BIC} and a count of the connected sets of theta graphs. Both
theorems on cacti were also checked by computer on all cacti with at most $14$ vertices (Section~\ref{sec:computer}).

\section{Preliminaries}\label{sec:prelim}

Let $G=(V(G),E(G))$ be a graph. For $u,v\in V(G)$ we denote by $\N(G)_v$ and $\N(G)_{u,v}$ the number of connected
sets of $G$ that contain $v$, and that contain both $u$ and $v$, respectively. For $S\subseteq V(G)$, the graph $G-S$
is obtained from $G$ by deleting all vertices of $S$, and $G[S]$ is the subgraph induced by $S$; we write $G-v$ for
$G-\{v\}$, and $|G|=|V(G)|$ for the order of $G$. The path, the cycle and the complete graph with $n$ vertices are
denoted by $P_n$, $C_n$ and $K_n$. A \emph{pendant vertex} is a vertex of degree one, and a \emph{pendant edge} is the
edge incident with a pendant vertex. A \emph{cut vertex} of a connected graph $G$ is a vertex $u$ such that $G-u$ is
disconnected, and a \emph{block} of $G$ is a maximal connected subgraph without a cut vertex of its own. A
\emph{bridge} is a block that is a single edge.

The blocks of a cactus are bridges and cycles. Since $\sum_B(|B|-1)=|G|-1$, where the sum is over all blocks $B$ of a
connected graph $G$, a cactus with $n$ vertices, $b$ bridges and $d$ cycles of lengths $m_1,\dots,m_d$ satisfies
\begin{equation}\label{eq:count}
n-1=b+\sum_{i=1}^d(m_i-1)\ \ge\ b+2d .
\end{equation}
In particular, a cactus in $\C_{n,d}$ all of whose cycles are triangles has exactly $e=n-1-2d$ bridges.

A \emph{rooted graph} $(F,r)$ is a connected graph $F$ with a distinguished vertex $r$, its root. We write
\[h(F)=\N(F)_r,\qquad s(F)=\N(F-r)\]
for the numbers of connected sets of $F$ that contain the root, respectively avoid it. So $\N(F)=h(F)+s(F)$; a single
vertex has $h=1$ and $s=0$, and $h(F)\ge2$ if $F$ has at least two vertices. \emph{Gluing} a rooted graph $(F,r)$ to
a graph $H$ at a vertex $x$ of $H$ means taking the disjoint union of $F$ and $H$ and identifying $r$ with $x$. If
$u$ is a cut vertex of $G$ and $X$ is the vertex set of a component of $G-u$, then the rooted graph $(G[X\cup\{u\}],u)$
is a \emph{branch} of $G$ at $u$. The graph $G$ is obtained by gluing its branches at $u$ together at their roots,
and the number of these branches is the number of blocks of $G$ that contain $u$.

\medskip
We mention some known results that are relevant to us. Lemma~\ref{lem:pathcycle} will be used without further
reference.

\begin{lemma}[see \cite{SW1,IJDM,TJM}]\label{lem:pathcycle}
For the path $P_n$ and a pendant vertex $u$ of $P_n$,
\[\N(P_n)=\binom{n+1}2\qquad\text{and}\qquad \N(P_n)_u=n .\]
For the cycle $C_n$ and $v\in V(C_n)$,
\[\N(C_n)_v=1+\binom n2\qquad\text{and}\qquad \N(C_n)=n^2-n+1 .\]
\end{lemma}

\begin{lemma}[gluing; see {\cite[Lemma~3.6]{JCMCC}} and {\cite[Lemma~4]{BIC}}]\label{lem:glue}
Let $G$ be obtained from two rooted graphs $(F_1,r_1)$ and $(F_2,r_2)$ by identifying $r_1$ with $r_2$ as $w$. Then
\[\N(G)_w=h(F_1)\,h(F_2)\qquad\text{and}\qquad \N(G)=s(F_1)+s(F_2)+h(F_1)\,h(F_2).\]
\end{lemma}

\begin{proof}
A connected set of $G$ that avoids $w$ lies in $F_1-r_1$ or in $F_2-r_2$. A connected set $S$ that contains $w$ is the
union of $S\cap V(F_1)$ and $S\cap V(F_2)$, which are connected sets of $F_1$ and $F_2$ containing the roots; conversely
every such union is connected.
\end{proof}

\begin{lemma}[re-hanging]\label{lem:rehang}
Let $H$ be a connected graph, $x,y\in V(H)$, and $(K,r)$ a rooted graph. If $G_x$ and $G_y$ are obtained by gluing $K$
to $H$ at $x$, respectively at $y$, then
\[\N(G_x)-\N(G_y)=\big(h(K)-1\big)\big(\N(H)_x-\N(H)_y\big).\]
\end{lemma}

\begin{proof}
By Lemma~\ref{lem:glue}, $\N(G_x)=s(K)+\N(H-x)+h(K)\N(H)_x=s(K)+\N(H)+(h(K)-1)\N(H)_x$, and likewise for $y$.
\end{proof}

The next lemma already appeared in \cite{JCMCC,TJM}; we include its short proof.

\begin{figure}[ht]
\centering
\begin{tikzpicture}[scale=0.8, v/.style={circle,draw,fill=white,inner sep=1.5pt}, blob/.style={draw,fill=gray!15,rounded corners=6pt}]
\draw[blob] (-1.6,-0.3) rectangle (0,0.3); \node at (-0.8,0) {$L$};
\draw[blob] (0,-0.45) rectangle (2,0.45); \node at (1,0) {$M$};
\draw[blob] (2,-0.3) rectangle (3.6,0.3); \node at (2.8,0) {$R$};
\node[v] at (0,0) {}; \node[v] at (2,0) {};
\node at (0,-0.75) {\footnotesize $l{=}u$}; \node at (2,-0.75) {\footnotesize $v{=}r$};
\node at (1,-1.35) {$G$};
\begin{scope}[xshift=6.3cm]
\draw[blob] (-1.5,0.15) rectangle (0,0.75); \node at (-0.8,0.45) {$L$};
\draw[blob] (-1.5,-0.75) rectangle (0,-0.15); \node at (-0.8,-0.45) {$R$};
\draw[blob] (0,-0.45) rectangle (2,0.45); \node at (1,0) {$M$};
\draw (0,0)--(-0.02,0.15); \draw (0,0)--(-0.02,-0.15);
\node[v] at (0,0) {}; \node[v] at (2,0) {};
\node at (0.25,-0.95) {\footnotesize $l{=}r{=}u$}; \node at (2.1,-0.75) {\footnotesize $v$};
\node at (0.6,-1.55) {$G'$};
\end{scope}
\begin{scope}[xshift=11.3cm]
\draw[blob] (0,-0.45) rectangle (2,0.45); \node at (1,0) {$M$};
\draw[blob] (2,0.15) rectangle (3.5,0.75); \node at (2.8,0.45) {$L$};
\draw[blob] (2,-0.75) rectangle (3.5,-0.15); \node at (2.8,-0.45) {$R$};
\node[v] at (0,0) {}; \node[v] at (2,0) {};
\node at (-0.1,-0.75) {\footnotesize $u$}; \node at (1.75,-0.95) {\footnotesize $l{=}r{=}v$};
\node at (1.4,-1.55) {$G''$};
\end{scope}
\end{tikzpicture}
\caption{The graphs $G$, $G'$ and $G''$ of Lemma~\ref{lem:reattach}.}
\label{fig:reattach}
\end{figure}
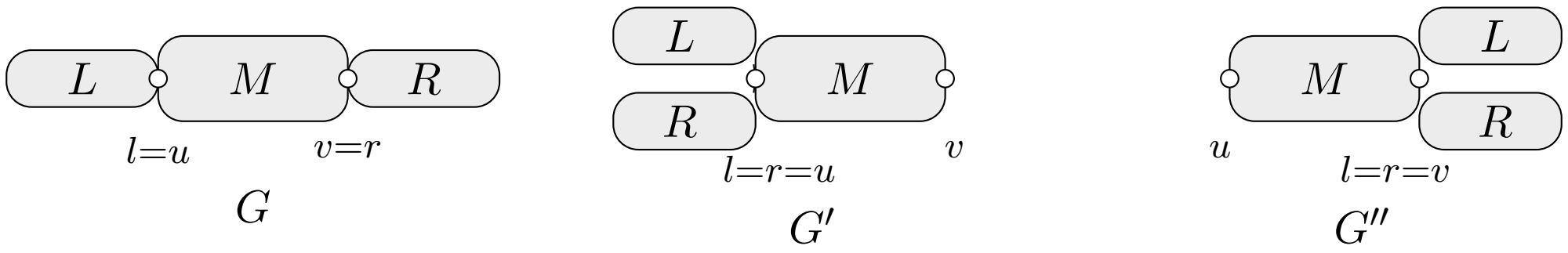

\begin{lemma}[re-attachment \cite{JCMCC,TJM}]\label{lem:reattach}
Let $L,M,R$ be three connected graphs with at least two vertices each, whose vertex sets are pairwise disjoint. Let
$l\in V(L)$, $r\in V(R)$ and $u,v\in V(M)$ with $u\ne v$. Denote by $G$ the graph obtained from $L,M,R$ by identifying
$l$ with $u$, and $r$ with $v$. Let $G'$ (resp.\ $G''$) be the graph obtained from $L,M,R$ by identifying both $l$ and
$r$ with $u$ (resp.\ with $v$); see Figure~\ref{fig:reattach}. Then
\begin{align*}
\N(G')-\N(G)&=\big(\N(R)_r-1\big)\big(\N(L)_l\cdot\N(M-v)_u-\N(M-u)_v\big),\\
\N(G'')-\N(G)&=\big(\N(L)_l-1\big)\big(\N(R)_r\cdot\N(M-u)_v-\N(M-v)_u\big).
\end{align*}
In particular, $\N(G')>\N(G)$ or $\N(G'')>\N(G)$.
\end{lemma}

\begin{proof}
Let $H$ be $L$ and $M$ glued at $l=u$. The connected sets of $H$ that contain $u$ but not $v$ consist of a connected
set of $L$ through $l$ and a connected set of $M-v$ through $u$, and those that contain $v$ but not $u$ lie in $M-u$.
So $\N(H)_u-\N(H)_v=\N(L)_l\cdot\N(M-v)_u-\N(M-u)_v$, and the first identity follows from Lemma~\ref{lem:rehang}
applied to $H$ and $K=R$. The second identity is symmetric. Finally, put $h_L=\N(L)_l\ge2$, $h_R=\N(R)_r\ge2$,
$x_u=\N(M-v)_u\ge1$ and $x_v=\N(M-u)_v\ge1$. If neither difference were positive, we would have $h_Lx_u\le x_v$ and
$h_Rx_v\le x_u$, hence $h_Lh_R\,x_u\le x_u$, which is impossible.
\end{proof}

\begin{lemma}[a triangle with three rooted graphs]\label{lem:triangle}
Let $G$ consist of a triangle $abc$ and rooted graphs $(A,a)$, $(B,b)$, $(C,c)$ glued at its vertices. With
$h_A=h(A)$, $s_A=s(A)$, and so on,
\[\N(G)=s_A+s_B+s_C+h_A+h_B+h_C+h_Ah_B+h_Ah_C+h_Bh_C+h_Ah_Bh_C .\]
\end{lemma}

\begin{proof}
A connected set that avoids the triangle lies in one of $A-a$, $B-b$, $C-c$. A connected set that meets the triangle
in a set $X\ne\emptyset$ is the union, over $x\in X$, of a connected set of the corresponding rooted graph that
contains its root; conversely every such union is connected, because any two vertices of the triangle are adjacent.
The seven nonempty sets $X\subseteq\{a,b,c\}$ give the seven products.
\end{proof}

\section{The maximum}\label{sec:max}

In this section we prove Theorem~\ref{thm:max}. Since $\C_{n,d}$ is finite, it contains a graph with the largest
number of connected sets; we call such a graph a maximiser.

\subsection*{Part 1: a maximiser has at most one cut vertex}
Let $G\in\C_{n,d}$ have two different cut vertices $u$ and $v$. Let $X$ be the vertex set of a (connected) component
of $G-u$ that does not contain $v$, and $Y$ the vertex set of a (connected) component of $G-v$ that does not contain
$u$. Then $X\cap Y=\emptyset$: otherwise $Y$, which is connected and avoids $u$, would lie in $X$; but $Y$ contains a
neighbour of $v$, so $v$ would lie in $X$.

Put $L=G[X\cup\{u\}]$, $R=G[Y\cup\{v\}]$ and $M=G-X-Y$. The graph $G-X$ is connected,
and $Y$ is joined to the rest of it only at $v$; so $M$ is connected, and it contains $u$ and $v$. Thus $G$ is obtained
from $L$, $M$, $R$ as in Lemma~\ref{lem:reattach}, and one of the graphs $G'$, $G''$ has more connected sets than $G$.
Both are cacti with the same blocks as $G$, hence they belong to $\C_{n,d}$. So $G$ is not a maximiser.

\subsection*{Part 2: bundles}
Let $G\in\C_{n,d}$ be a maximiser, $d\ge1$. By Part 1, $G$ has at most one cut vertex. If $G$ has no cut vertex,
then it is a single block, hence a cycle. If $G$ has exactly one cut vertex $w$, then every block contains $w$, and
every bridge is a pendant edge at $w$. In both cases $G$ consists of cycles $C_{m_1},\dots,C_{m_d}$ and $p\ge0$
pendant edges that all share one vertex $w$; we call such a graph a \emph{bundle} (for $d=1$ and $p=0$ it is the
cycle $C_n$). Since $\N(C_m)_w=1+\binom m2$ and $\N(C_m-w)=\N(P_{m-1})=\binom m2$, Lemma~\ref{lem:glue} gives for a
bundle
\begin{equation}\label{eq:bundle}
\N=2^p\prod_{i=1}^d\Big(1+\binom{m_i}2\Big)+p+\sum_{i=1}^d\binom{m_i}2 .
\end{equation}
If all $m_i=3$, the bundle is $\PFG(n,d)$, and by \eqref{eq:count} we have $n-1=p+2d$, so that
$\N(\PFG(n,d))=2^{p}4^{d}+p+3d=2^{n-1}+n-1+d$.

\subsection*{Part 3: shortening a cycle}
Consider a bundle that contains a cycle $C_{m}$ with $m\ge4$, and replace this cycle by $C_{m-1}$ and a new pendant
edge at $w$. The result is again a bundle in $\C_{n,d}$. By \eqref{eq:bundle}, the number of connected sets changes by
\[\delta=q\Big(2+2\binom{m-1}2-1-\binom m2\Big)+1+\binom{m-1}2-\binom m2
=q\Big(1+\frac{(m-1)(m-4)}2\Big)-(m-2),\]
where $q\ge1$ is the product of $2^p$ and of the factors $1+\binom{m_j}2$ of the $d-1$ other cycles (an empty
product is equal to $1$). For $m\ge6$ we get
$\delta\ge 1+\frac{(m-1)(m-4)}2-(m-2)=\frac{(m-2)(m-5)}2>0$. For $m=5$, $\delta=3q-3$, which is positive unless
$q=1$. For $m=4$, $\delta=q-2$, which is positive unless $q\le2$. Now $q=1$ means that the bundle is the single cycle,
and $q=2$ means that it is the cycle with one pendant edge. Hence a bundle with a cycle of length at least $4$ is not
a maximiser, unless it is $C_4$, $C_5$, or $C_4$ with a pendant edge; these three graphs have $(n,d)=(4,1)$ or
$(5,1)$.

\subsection*{Conclusion}
If $(n,d)\notin\{(4,1),(5,1)\}$, then by Parts 1 to 3 the only possible maximiser is the bundle of triangles
$\PFG(n,d)$, with $\N=2^{n-1}+n-1+d$. For $(n,d)=(4,1)$ the candidates are $C_4$, with $13$ connected sets, and
$\PFG(4,1)$, with $12$. For $(n,d)=(5,1)$ the candidates are $C_5$, the cycle $C_4$ with a pendant edge, and
$\PFG(5,1)$; by \eqref{eq:bundle} each of them has $21$ connected sets. This proves Theorem~\ref{thm:max}. \qed

\section{The minimum}\label{sec:min}

In this section we prove Theorem~\ref{thm:min}.

\subsection{Cycles are triangles, and cut vertices lie in two blocks}

\begin{lemma}\label{lem:tri}
Let $G$ be a cactus with a cycle $v_1v_2\cdots v_k$, $k\ge4$. Then there is a cactus $G'$ with the same numbers of
vertices and cycles as $G$, in which this cycle is replaced by a triangle and $k-3$ bridges, such that
$\N(G')<\N(G)$.
\end{lemma}

\begin{figure}[ht]
\centering
\begin{tikzpicture}[scale=0.85, v/.style={circle,draw,fill=white,inner sep=1.5pt}]
\foreach \i/\a in {1/150,2/90,3/30,4/-30,5/-90,6/-150} \node[v] (g\i) at (\a:1.1) {};
\draw (g1)--(g2)--(g3)--(g4)--(g5)--(g6)--(g1);
\node at (150:1.5) {\footnotesize $v_1$}; \node at (90:1.45) {\footnotesize $v_2$}; \node at (30:1.5) {\footnotesize $v_3$};
\node at (-30:1.55) {\footnotesize $v_4$}; \node at (-90:1.45) {\footnotesize $v_5$}; \node at (-150:1.55) {\footnotesize $v_6$};
\node at (0,-2.1) {$G$};
\draw[->,thick] (2.3,0)--(3.2,0);
\begin{scope}[xshift=5.6cm]
\foreach \i/\a in {1/150,2/90,3/30,4/-30,5/-90,6/-150} \node[v] (h\i) at (\a:1.1) {};
\draw (h1)--(h2)--(h3)--(h4)--(h5)--(h6);
\draw (h6)--(h4);
\node at (150:1.5) {\footnotesize $v_1$}; \node at (90:1.45) {\footnotesize $v_2$}; \node at (30:1.5) {\footnotesize $v_3$};
\node at (-30:1.55) {\footnotesize $v_4$}; \node at (-90:1.45) {\footnotesize $v_5$}; \node at (-150:1.55) {\footnotesize $v_6$};
\node at (0,-2.1) {$G'$};
\end{scope}
\end{tikzpicture}
\caption{Lemma~\ref{lem:tri} for $k=6$: the edge $v_6v_1$ is replaced by the edge $v_6v_4$ (the rooted graphs
$G_1,\dots,G_6$ glued at the vertices are not drawn).}
\label{fig:tri}
\end{figure}
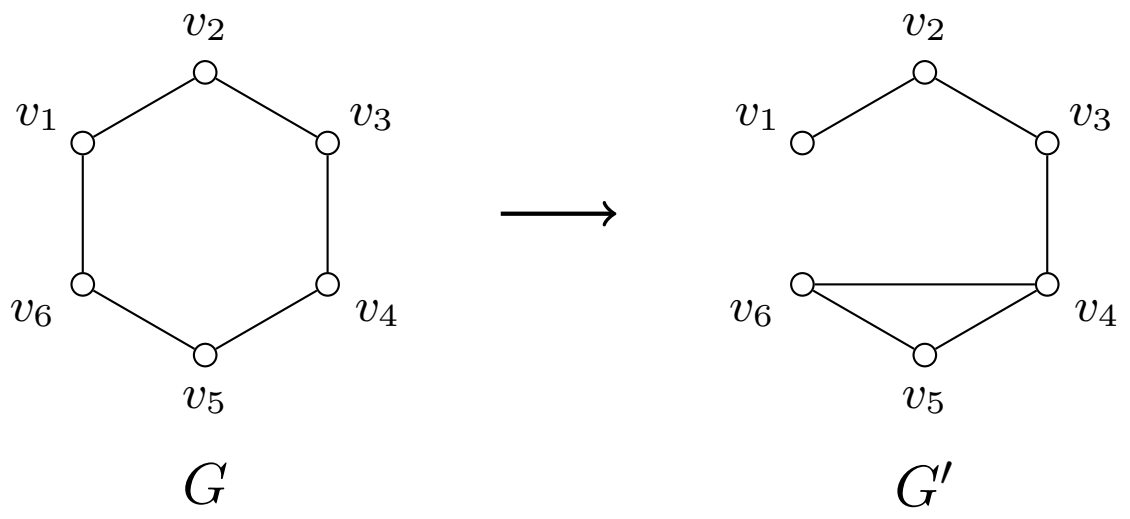

\begin{proof}
The graph $G$ is the cycle with rooted graphs $(G_i,v_i)$ glued at its vertices ($G_i$ may be a single vertex). Let
$M$ be the path $v_1\cdots v_{k-2}$ with $G_1,\dots,G_{k-2}$ glued to it. Reversing the cycle exchanges $v_1$ with
$v_{k-2}$ and $v_{k-1}$ with $v_k$, so we may assume that $\N(M)_{v_1}\ge\N(M)_{v_{k-2}}$. Let
\[G'=G-v_kv_1+v_kv_{k-2};\]
in $G'$ the vertices $v_{k-2},v_{k-1},v_k$ form a triangle and $v_1\cdots v_{k-2}$ is a path of bridges
(Figure~\ref{fig:tri}). Since $G-v_k=G'-v_k$, we have $\N(G)-\N(G')=\N(G)_{v_k}-\N(G')_{v_k}=
h(G_k)\,(\N(H)_{v_k}-\N(H')_{v_k})$ by Lemma~\ref{lem:glue}, where $H$ and $H'$ are $G$ and $G'$ without the
non-root vertices of $G_k$.

Put $g=h(G_{k-1})$, $x=\N(M)_{v_1}$, $x'=\N(M)_{v_{k-2}}$ and $z=\N(M-v_1)_{v_{k-2}}\ge1$ (here we use $k\ge4$:
$v_{k-2}\ne v_1$). In $H'$ the vertex $v_k$ is adjacent to $v_{k-1}$ and $v_{k-2}$ only, so a connected set containing
$v_k$ is $v_k$ together with, optionally, a connected set of $G_{k-1}$ through $v_{k-1}$ and, optionally, a connected
set of $M$ through $v_{k-2}$; thus $\N(H')_{v_k}=(1+g)(1+x')$. In $H$ the following sets containing $v_k$ are connected
and pairwise different: $v_k$ alone or with a connected set of $M$ through $v_1$ (these are $1+x$ sets); and $v_k$
with a connected set of $G_{k-1}$ through $v_{k-1}$, together with nothing, or with a connected set of $M$ through
$v_1$, or with a connected set of $M-v_1$ through $v_{k-2}$ (these are $g(1+x+z)$ sets). Hence
\[\N(H)_{v_k}-\N(H')_{v_k}\ \ge\ (1+g)(x-x')+gz\ \ge\ gz>0.\qedhere\]
\end{proof}

\begin{lemma}\label{lem:two}
Let $G$ be obtained by gluing three rooted graphs $(H_1,u)$, $(H_2,u)$ and $(K,u)$, each with at least two vertices,
at one vertex $u$, and let $v_i$ be a neighbour of $u$ in $H_i$ ($i=1,2$). Let $G_i$ be obtained from $G$ by moving $K$
from $u$ to $v_i$. Then $\N(G_1)<\N(G)$ or $\N(G_2)<\N(G)$.
\end{lemma}

\begin{proof}
Let $H$ be $H_1$ and $H_2$ glued at $u$. By Lemma~\ref{lem:rehang}, $\N(G_i)-\N(G)=(h(K)-1)(\N(H)_{v_i}-\N(H)_u)$, and
$h(K)\ge2$. Put $A_i=\N(H_i-u)_{v_i}$, $a_i=\N(H_i-v_i)_u\ge1$ and $Q_i=\N(H_i)_u$. Adding $u$ to a connected set of
$H_i-u$ that contains $v_i$ gives a connected set of $H_i$ containing $u$ and $v_i$, because $u$ and $v_i$ are adjacent;
hence $Q_i\ge A_i+a_i\ge A_i+1$. The connected sets of $H$ that contain both $v_1$ and $u$ cancel in the difference
$\N(H)_{v_1}-\N(H)_u$; those that contain $v_1$ but not $u$ lie in $H_1-u$, and those that contain $u$ but not $v_1$
consist of a connected set of $H_1-v_1$ through $u$ and a connected set of $H_2$ through $u$. So
\[\N(H)_{v_1}-\N(H)_u=A_1-a_1Q_2,\qquad\text{and likewise}\qquad \N(H)_{v_2}-\N(H)_u=A_2-a_2Q_1 .\]
If $A_1<Q_2$, then $A_1-a_1Q_2<Q_2(1-a_1)\le0$. Otherwise $Q_1\ge A_1+1>Q_2>A_2$, and
$A_2-a_2Q_1<Q_1(1-a_2)\le0$. So one of the two differences is negative. This completes the proof of the lemma.
\end{proof}

If a cut vertex $u$ of a cactus $G$ lies in three or more blocks, then $G$ has at least three branches at $u$, and
Lemma~\ref{lem:two} applies with two of them as $H_1$, $H_2$ and the union of the others as $K$. The operations of
Lemmas~\ref{lem:tri} and~\ref{lem:two} keep the graph a cactus with the same numbers of vertices and cycles. We
conclude:

\begin{corollary}\label{cor:reduced}
In a cactus that minimises $\N$ on $\C_{n,d}$, every cycle is a triangle and every cut vertex lies in exactly two
blocks.
\end{corollary}

\subsection{Chains}
A \emph{chain} is a cactus whose blocks $B_1,\dots,B_m$ ($m\ge1$) are bridges or triangles, such that $B_i$ and
$B_{i+1}$ share exactly one vertex for $1\le i<m$ and no other two blocks meet. We describe a chain by the word
$w_1\cdots w_m$, where $w_i=T$ if $B_i$ is a triangle and $w_i=E$ if $B_i$ is a bridge; as graphs, a word and its
reverse are the same. For example, $E^{\,n-1}$ is the path $P_n$, $T^{d}$ is a chain of $d$ triangles, and
\[\BSG(n,d)=T^{\lfloor d/2\rfloor}E^{\,e}\,T^{\lceil d/2\rceil},\qquad e=n-1-2d.\]

Let $W$ be a chain with blocks $B_1,\dots,B_m$. Its \emph{spine} is $v_0,v_1,\dots,v_m$, where $v_i$ is the common
vertex of $B_i$ and $B_{i+1}$ for $1\le i<m$, and $v_0\in B_1$, $v_m\in B_m$ are vertices that are not cut vertices
($v_0\ne v_1$ and $v_m\ne v_{m-1}$; if $m=1$ they are two vertices of $B_1$). If $B_1$ or $B_m$ is a triangle, there
are two choices for $v_0$ or $v_m$; they are exchanged by an automorphism of $W$, so the choice does not matter. Thus
$B_i\supseteq\{v_{i-1},v_i\}$, and a triangle $B_i$ has one more vertex, its \emph{apex}. Put
\[x_i=2 \text{ if } B_i \text{ is a triangle},\qquad x_i=1 \text{ if } B_i \text{ is a bridge},\qquad x_0=x_{m+1}=1,\]
and $\pi_q=x_1x_2\cdots x_q$ for $0\le q\le m$ (so $\pi_0=1$). The \emph{rooted chain} with word $w_1\cdots w_m$ is
this chain rooted at $v_0\in B_1$; as rooted graphs, a word and its reverse are different in general.

\begin{lemma}[counting in a chain]\label{lem:window}
Let $W$ be a chain with $m$ blocks, $d$ of which are triangles. Then
\begin{equation}\label{eq:window}
\N(W)=d+\sum_{0\le p<q\le m+1}x_px_{p+1}\cdots x_q .
\end{equation}
Moreover,
\begin{equation}\label{eq:rooted}
\N(W)_{v_0}=\sum_{q=1}^{m}\pi_q+\pi_m,\qquad \N(W)_{v_0,v_m}=\pi_m,\qquad
\N(W-v_0)_{v_m}=\pi_m\sum_{j=0}^{m-1}\frac1{\pi_j}.
\end{equation}
\end{lemma}

\begin{proof}
A connected set without spine vertices is a single apex; there are $d$ of them. Let $S$ be a connected set with at
least one spine vertex. The spine vertices of $S$ are consecutive, say $v_p,\dots,v_{q-1}$ with $0\le p<q\le m+1$,
because $v_i$ separates $v_{i-1}$ from $v_{i+1}$ for $0<i<m$. The apex of a triangle $B_i$ may belong to $S$ exactly
when $v_{i-1}\in S$ or $v_i\in S$, that is, when $p\le i\le q$; and any choice of such apexes gives a connected set. So
the number of connected sets with spine part $v_p,\dots,v_{q-1}$ is $x_p\cdots x_q$, which proves
\eqref{eq:window}. The sets containing $v_0$ are those with $p=0$; the product is $\pi_q$ for $q\le m$ and $\pi_m$ for
$q=m+1$. Those containing $v_0$ and $v_m$ have $p=0$ and $q=m+1$. Those containing $v_m$ but not $v_0$ have $q=m+1$
and $1\le p\le m$, with product $\pi_m/\pi_{p-1}$.
\end{proof}

\begin{lemma}[the best chain]\label{lem:best}
For $a,b,e\ge0$ with $a+b+e\ge1$, and $d=a+b$,
\begin{equation}\label{eq:TET}
\N(T^aE^eT^b)=9\cdot2^{d}-3d-8+\binom e2-4e+3e\,(2^a+2^b).
\end{equation}
Among all chains with $d$ triangles and $e$ bridges, $\N$ is smallest exactly for
$T^{\lfloor d/2\rfloor}E^{\,e}\,T^{\lceil d/2\rceil}$.
\end{lemma}

\begin{proof}
\emph{The formula.} Let $c_i$ be the number of connected sets of $B_1\cup\dots\cup B_i$ that contain $v_i$, and $N_i$
the number of all its connected sets; $c_0=N_0=1$. If $B_{i+1}$ is a bridge, the new connected sets are
$\{v_{i+1}\}$ and $\{v_{i+1}\}\cup S$, where $S$ is an old set through $v_i$; so $c_{i+1}=c_i+1$ and
$N_{i+1}=N_i+c_i+1$. If $B_{i+1}$ is a triangle with apex $t$, the new connected sets are $X$ and $X\cup S$, where $X$
is one of $\{v_{i+1}\}$, $\{t\}$, $\{v_{i+1},t\}$ and $S$ is an old set through $v_i$; so $c_{i+1}=2c_i+2$ and
$N_{i+1}=N_i+3c_i+3$. We now go through the three parts of the word $T^aE^eT^b$.

\emph{Part (i): the first $a$ triangles.} Since $c_{i+1}+2=2(c_i+2)$ and $c_0+2=3$, we have $c_i=3\cdot2^i-2$ for
$0\le i\le a$. Hence
\[N_a=1+\sum_{i=0}^{a-1}(3c_i+3)=1+\sum_{i=0}^{a-1}\big(9\cdot2^i-3\big)=9\cdot2^a-3a-8 .\]

\emph{Part (ii): the $e$ bridges.} Here $c_{a+j}=c_a+j=3\cdot2^a-2+j$ for $0\le j\le e$, and the $j$-th bridge adds
$c_{a+j-1}+1=3\cdot2^a-2+j$ connected sets. So the bridges add
\[\sum_{j=1}^{e}\big(3\cdot2^a-2+j\big)=e\,(3\cdot2^a-2)+\binom{e+1}2\]
connected sets, and after them $c_{a+e}+2=3\cdot2^a+e$.

\emph{Part (iii): the last $b$ triangles.} The number $c_i+2$ doubles again at each step, so
$c_{a+e+j}+2=2^j(3\cdot2^a+e)$ for $0\le j\le b$, and the $(j+1)$-th of these triangles adds
$3c_{a+e+j}+3=3\big(2^j(3\cdot2^a+e)-1\big)$ connected sets. So the last $b$ triangles add
\[\sum_{j=0}^{b-1}3\big(2^j(3\cdot2^a+e)-1\big)=3\,(3\cdot2^a+e)(2^b-1)-3b\]
connected sets.

Adding the three parts, and using $a+b=d$ and $\binom{e+1}2-5e=\binom e2-4e$, we obtain
\begin{align*}
\N(T^aE^eT^b)&=\big(9\cdot2^a-3a-8\big)+\Big(e\,(3\cdot2^a-2)+\binom{e+1}2\Big)+\Big(3\,(3\cdot2^a+e)(2^b-1)-3b\Big)\\
&=9\cdot2^{a+b}-3(a+b)-8+\binom{e+1}2-5e+3e\,(2^a+2^b),
\end{align*}
which is \eqref{eq:TET}.

\emph{Exchanging two neighbouring blocks.} Call the term of \eqref{eq:window} with the indices $p<q$ the
\emph{window} $[p,q]$. Let $1\le i<m$ and
\[\lambda=\sum_{p=0}^{i-1}x_p\cdots x_{i-1},\qquad \varrho=\sum_{q=i+2}^{m+1}x_{i+2}\cdots x_q .\]
The windows that contain both or none of $i,i+1$ are not affected by exchanging the blocks $B_i$ and $B_{i+1}$; the
windows with $q=i$ contribute $x_i\lambda$, and those with $p=i+1$ contribute $x_{i+1}\varrho$. Hence the exchange
changes $\N$ by
\begin{equation}\label{eq:swap}
(x_{i+1}-x_i)(\lambda-\varrho).
\end{equation}

\emph{No run of triangles between two bridges.} Let $W$ be a chain with the smallest $\N$ among the chains with $d$
triangles and $e$ bridges, and suppose that its word contains $ET^kE$ with $k\ge1$, at the positions
$i,i+1,\dots,i+k+1$. Let $\lambda$ be the sum of the products $x_p\cdots x_{i-1}$ ($0\le p\le i-1$) and $\varrho'$
the sum of the products $x_{i+k+2}\cdots x_q$ ($i+k+2\le q\le m+1$). Exchanging $B_i$ and $B_{i+1}$ (that is,
$ET\to TE$) changes $\N$ by $\lambda-\varrho_1$, where, by \eqref{eq:swap}, $\varrho_1$ is the sum of the products
$x_{i+2}\cdots x_q$ over $i+2\le q\le m+1$. The blocks $B_{i+2},\dots,B_{i+k}$ are triangles and $B_{i+k+1}$ is a
bridge. So the products with $q\le i+k$ are $2,2^2,\dots,2^{k-1}$ (there is none if $k=1$), the product with
$q=i+k+1$ is $2^{k-1}$, and the products with $q\ge i+k+2$ are $2^{k-1}x_{i+k+2}\cdots x_q$, with sum
$2^{k-1}\varrho'$. Therefore
\[\varrho_1=(2+\dots+2^{k-1})+2^{k-1}+2^{k-1}\varrho'=2^{k-1}(\varrho'+3)-2\ \ge\ \varrho'+1 .\]
In the same way, exchanging $B_{i+k}$ and $B_{i+k+1}$ (that is, $TE\to ET$) changes $\N$ by $\varrho'-\lambda_1$ with
$\lambda_1=2^{k-1}(\lambda+3)-2\ge \lambda+1$. As $W$ is minimal, $\lambda\ge \varrho_1\ge \varrho'+1$ and
$\varrho'\ge \lambda_1\ge \lambda+1$, a contradiction. So every maximal run of triangles contains $B_1$ or $B_m$, and
the word is $T^aE^eT^b$ for some $a,b$ with $a+b=d$. By \eqref{eq:TET}, and since $2^a+2^{d-a}$ is smallest exactly
for $a\in\{\lfloor d/2\rfloor,\lceil d/2\rceil\}$, the claim follows (for $e=0$ there is only one chain).
\end{proof}

\subsection{Triangles with three cut vertices}

\begin{figure}[ht]
\centering
\begin{tikzpicture}[scale=0.9, v/.style={circle,draw,fill=white,inner sep=1.5pt}, blob/.style={draw,fill=gray!15,rounded corners=6pt}]
\draw[blob] (-2.2,-0.32) rectangle (0,0.32); \node at (-1.1,0) {$A$};
\draw[blob] (1.2,-0.32) rectangle (2.9,0.32); \node at (2.05,0) {$B$};
\draw[blob] (0.05,1.0) rectangle (1.15,1.9); \node at (0.6,1.5) {$C$};
\draw (0,0)--(1.2,0)--(0.6,1.0)--cycle;
\node[v] (a) at (0,0) {}; \node[v] (b) at (1.2,0) {}; \node[v] (c) at (0.6,1.0) {}; \node[v] (y) at (-2.2,0) {};
\node at (0.05,-0.55) {\footnotesize $a$}; \node at (1.15,-0.55) {\footnotesize $b$}; \node at (1.05,0.82) {\footnotesize $c$};
\node at (-2.2,-0.55) {\footnotesize $y$};
\node at (0.6,-1.25) {$G$};
\draw[->,thick] (3.45,0.3)--(4.25,0.3);
\begin{scope}[xshift=7.6cm]
\draw[blob] (-2.8,-0.4) rectangle (-1.2,0.4); \node at (-2.0,0) {$C$};
\draw[blob] (0,-0.32) rectangle (2.2,0.32); \node at (1.1,0) {$A$};
\draw[blob] (2.2,-0.32) rectangle (3.9,0.32); \node at (3.05,0) {$B$};
\draw (-1.2,0)--(0,0)--(-0.6,1.0)--cycle;
\node[v] at (-1.2,0) {}; \node[v] at (0,0) {}; \node[v] at (-0.6,1.0) {}; \node[v] at (2.2,0) {};
\node at (-1.15,-0.65) {\footnotesize $c$}; \node at (0,-0.55) {\footnotesize $y$}; \node at (-0.6,1.3) {\footnotesize $t$};
\node at (2.2,-0.55) {\footnotesize $a{=}b$};
\node at (0.55,-1.25) {$G'$};
\end{scope}
\end{tikzpicture}
\caption{Lemma~\ref{lem:straight}: the chain $A$ is reversed; $B$ now hangs at the root of $A$, and the triangle
with $C$ hangs at the far end of $A$.}
\label{fig:straight}
\end{figure}
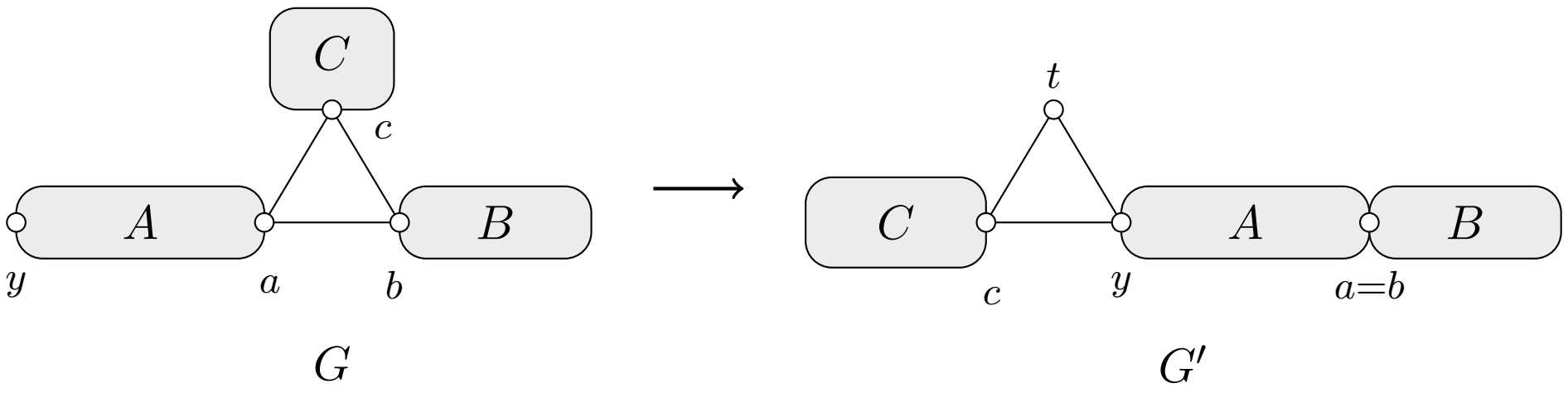

\begin{lemma}[straightening]\label{lem:straight}
Let $G$ consist of a triangle $abc$ and rooted graphs $(A,a)$, $(B,b)$, $(C,c)$ glued at its vertices, where $A$ is a
rooted chain (so $a$ is its spine vertex $v_0$), $h(C)\ge2$ and $h(A)\le h(B)$. Let $y=v_m$ be the last spine
vertex of $A$. Let $G'$ be obtained as follows: glue $A$ and $B$ at their roots, and glue to the result, at $y$, a new
triangle $yct$ that carries $C$ at $c$ and nothing at $t$ (Figure~\ref{fig:straight}). Then $G'$ has the same numbers
of vertices and cycles as $G$, it is a cactus if $G$ is one, and
\[\N(G')<\N(G).\]
\end{lemma}

\begin{proof}
The graph $G$ has $|A|+|B|+|C|$ vertices, and $G'$ has $(|A|+|B|-1)+|C|+1$ vertices; the triangle $abc$ is replaced by
the triangle $yct$, and no other block changes. Write $h_A=h(A)$, $s_A=s(A)$, and so on, and
\[\beta=\N(A)_{a,y},\qquad \alpha=\N(A-a)_y .\]
Let $Z$ be the graph obtained by gluing $A$ and $B$ at their roots, rooted at $y$. A connected set of $Z$ that contains
$y$ either avoids $a$ (there are $\alpha$ such sets) or consists of a connected set of $A$ containing $a$ and $y$ and
a connected set of $B$ containing its root; so $h_Z=\alpha+\beta h_B$. Moreover $\N(Z)=s_A+s_B+h_Ah_B$ by
Lemma~\ref{lem:glue}. We apply Lemma~\ref{lem:triangle} to $G$, and to $G'$ (the triangle $yct$ with $Z$ at $y$,
$C$ at $c$ and a single vertex, which has $h=1$ and $s=0$, at $t$):
\begin{align*}
\N(G)&=s_A+s_B+s_C+h_A+h_B+h_C+h_Ah_B+h_Ah_C+h_Bh_C+h_Ah_Bh_C,\\
\N(G')&=(\N(Z)-h_Z)+s_C+1+2h_Z+2h_C+2h_Zh_C .
\end{align*}
Subtracting, we get
\begin{equation}\label{eq:D}
\N(G)-\N(G')=D_1+h_C\,D_2,\qquad D_1=h_A+h_B-1-h_Z,\quad D_2=h_A+h_B+h_Ah_B-1-2h_Z .
\end{equation}
It remains to show that the right-hand side of \eqref{eq:D} is positive. We do this in three steps. In Step~1 we
show that $D_2$ is positive; then $D_1+h_CD_2$ does not decrease when $h_C$ grows, so it suffices to consider the
smallest possible value $h_C=2$. In Step~2 we use the assumption $h_B\ge h_A$ to bound $D_1+2D_2$ from below by a
number $F$ that depends only on the chain $A$. In Step~3 we show that $F$ is positive for every chain $A$.

Let $A$ have $m$ blocks, and put $p=\pi_m$, $S=\sum_{q=1}^{m-1}\pi_q$ and $U=\sum_{j=0}^{m-1}1/\pi_j$. By
\eqref{eq:rooted}, $h_A=S+2p$, $\beta=p$ and $\alpha=pU$. Note that $h_A\ge 2p$, and that
$1+S=\sum_{j=0}^{m-1}\pi_j\ge U$ because every $\pi_j\ge1$.

\emph{Step 1: $D_2\ge h_A-1>0$.} We have $D_2=(h_A-1-2\alpha)+h_B(1+h_A-2\beta)=(h_A-1-2pU)+h_B(1+S)$, and
$h_B(1+S)\ge h_A(1+S)\ge 2p\,U$ by the two facts just noted.

\emph{Step 2.} As $h_C\ge2$ and $D_2>0$, \eqref{eq:D} gives $\N(G)-\N(G')\ge D_1+2D_2
=3h_A-3-5\alpha+h_B(3+2h_A-5\beta)$. Here $3+2h_A-5\beta=3+2S-p\ge1$: if $m\ge2$ then $p\le2\pi_{m-1}\le2S$, and if
$m=1$ then $S=0$ and $p\le2$. Using $h_B\ge h_A$ again, we obtain
\[\N(G)-\N(G')\ \ge\ F:=2h_A^2+6h_A-3-5\alpha-5\beta h_A=2S^2+3Sp-2p^2+6S+12p-3-5pU .\]

\emph{Step 3: $F>0$.} Let $2^r=\pi_{m-1}$. The numbers $\pi_0,\dots,\pi_{m-1}$ are non-decreasing, each of them is
equal to the previous one or to twice it, and $\pi_0=1$; so each of the values $1,2,4,\dots,2^r$ occurs among them at
least once, and $p\in\{2^r,2^{r+1}\}$. Fix $p$ and regard $F$ as a function of $S$ and $U$. If every value occurs
exactly once, then $S=S^*:=2^{r+1}-2$ and $U=U^*:=2-2^{-r}$. The actual pair $(S,U)$ is reached from $(S^*,U^*)$ by
adding the further occurrences one at a time; a further occurrence of a value $v\ge1$ raises $S$ by $v$ and $U$ by
$1/v$, and so changes $F$ by
\[2(2Sv+v^2)+3pv+6v-\frac{5p}{v}\ \ge\ 4S+2+3p+6-5p=4S+8-2p\ \ge\ 2p>0,\]
because $S\ge S^*\ge p-2$ throughout. Hence $F\ge F^*$, the value of $F$ at $(S^*,U^*)$. If $p=2^{r+1}$, then
$S^*=p-2$, $pU^*=2p-2$ and $F^*=3(p-1)^2>0$. If $p=2^r$, then $S^*=2p-2$, $pU^*=2p-1$ and $F^*=12p^2-8p-2>0$.

By Steps~1 to~3, $\N(G)-\N(G')\ge F\ge F^*>0$. This completes the proof of Lemma~\ref{lem:straight}.
\end{proof}

\begin{remark}\label{rem:direction}
In the following examples the three rooted graphs are rooted chains, given by their words.

(a) The condition $h(A)\le h(B)$ is needed. Let $A=ET$ (the bridge of $A$ contains the root $a$) and $B=C=E$. Then
$\N(G)=62$, while the graph $G'$ of the lemma has $64$ connected sets; here $h(A)=5>h(B)=2$. The lemma applied with
$A$ and $B$ exchanged gives a graph with $54$ connected sets.

(b) It is essential that $A$ is reversed. If instead $B$ is moved to the far end $y$ of $A$ (so that $A$ still
hangs at the triangle by its root), then $\N$ can increase: for $A=B=E^2T^3$ (the two bridges first) and $C=E$ we
have $\N(G)=2031$, this move gives a graph with $2100$ connected sets, and $G'$ has $1848$ connected sets.

(c) The bounds of Steps 2 and 3 of the proof are attained: for $A=B=C=E$ we have $\N(G)-\N(G')=29-27=2=F^*$.
\end{remark}

\subsection{Proof of Theorem~\ref{thm:min}}
Let $G$ minimise $\N$ on $\C_{n,d}$. By Corollary~\ref{cor:reduced}, every cycle of $G$ is a triangle and every cut
vertex lies in exactly two blocks. Consider the graph $\mathcal T$ whose nodes are the blocks of $G$, two blocks being
adjacent if they share a vertex. Since every cut vertex lies in exactly two blocks, $\mathcal T$ is a tree: it is
obtained from the block--cut tree of $G$, which is a tree \cite[Section~3.1]{Diestel}, by suppressing the cut
vertices, all of which have degree two in that tree. The number of neighbours of a block in $\mathcal T$ is the
number of cut vertices that it contains.

Suppose that some triangle of $G$ contains three cut vertices. Root $\mathcal T$ at a leaf, and let $abc$ be such a
triangle at the largest distance from the root. Then $G$ is the triangle $abc$ with three rooted graphs glued at
$a$, $b$, $c$ (the branches at $a,b,c$ that do not contain the triangle), and two of them, say $(A,a)$ and $(B,b)$,
lie on the side away from the root. By the choice of the triangle, every block of $A$ and of $B$ contains at most two
cut vertices of $G$; so the blocks of $A$ form a path in $\mathcal T$ that starts at the block containing $a$, and $a$
is not a cut vertex of $A$. Thus $A$ is a rooted chain with $v_0=a$, and likewise $B$ is a rooted chain with $v_0=b$.
We name them so that $h(A)\le h(B)$. The third rooted graph $(C,c)$ has at least two vertices, so $h(C)\ge2$. Now
Lemma~\ref{lem:straight} gives a cactus $G'\in\C_{n,d}$ with $\N(G')<\N(G)$, a contradiction.

Hence every block of $G$ contains at most two cut vertices, $\mathcal T$ is a path, and $G$ is a chain with $d$
triangles and, by \eqref{eq:count}, $e=n-1-2d$ bridges. Lemma~\ref{lem:best} shows that
$G=T^{\lfloor d/2\rfloor}E^{\,e}\,T^{\lceil d/2\rceil}=\BSG(n,d)$ and, with $a=\lfloor d/2\rfloor$ and
$b=\lceil d/2\rceil$ in \eqref{eq:TET}, that $\N(G)=\mu(n,d)$. \qed

\section{Consequences, remarks and open problems}\label{sec:final}

\subsection{Cacti with at least, or at most, $d$ cycles}
More cycles force more connected sets, in the following sense.

\begin{corollary}\label{cor:mono}
\begin{enumerate}
\item[(a)] If $n\ge 2d+3$, then $\mu(n,d+1)>\mu(n,d)$. Consequently, for $0\le d\le(n-1)/2$, every cactus with $n$
vertices and at least $d$ cycles has at least $\mu(n,d)$ connected sets, with equality only for $\BSG(n,d)$.
\item[(b)] Let $d\ge1$, $n\ge2d+1$ and $(n,d)\notin\{(4,1),(5,1)\}$. Every cactus with $n$ vertices and at most $d$
cycles has at most $2^{n-1}+n-1+d$ connected sets, with equality only for $\PFG(n,d)$.
\item[(c)] For $n\ge3$ and $n\ne4$, every cactus with $n$ vertices has at most
$2^{n-1}+n-1+\lfloor (n-1)/2\rfloor$ connected sets, with equality only for $\PFG(n,\lfloor (n-1)/2\rfloor)$; for
$n=4$ the maximum is $13$, attained only by $C_4$.
\end{enumerate}
\end{corollary}

\begin{proof}
(a) Let $e=n-1-2d\ge2$ and $j=\lfloor d/2\rfloor$. Passing from $d$ to $d+1$ replaces $e$ by $e-2$, and the number
$2^{\lfloor d/2\rfloor}+2^{\lceil d/2\rceil}$, which is $2\cdot2^j$ for $d=2j$ and $3\cdot2^j$ for $d=2j+1$, by
$3\cdot2^j$, respectively $4\cdot2^j$. A direct computation with the formula of Theorem~\ref{thm:min} gives
\[\mu(n,d+1)-\mu(n,d)=\begin{cases}9\cdot4^j-18\cdot2^j+8+e\,(3\cdot2^j-2)&\text{if } d=2j,\\[2pt]
18\cdot4^j-24\cdot2^j+8+e\,(3\cdot2^j-2)&\text{if } d=2j+1.\end{cases}\]
For $j\ge1$ both expressions are positive, since $4^j\ge2\cdot2^j$. For $j=0$ they are $e-1$ and $e+2$, which
are positive as $e\ge2$. The second statement follows from Theorem~\ref{thm:min}.

(b) and (c) By Theorem~\ref{thm:max} and the result on trees ($2^{n-1}+n-1$ for the star \cite{SW1}), the maximum of
$\N$ over the cacti with $n$ vertices and $j$ cycles is $2^{n-1}+n-1+j$ for all $j\ge0$, except that it is $13$
instead of $12$ for $(n,j)=(4,1)$; and it is attained only by $\PFG(n,j)$, except for $(n,j)=(4,1)$ and $(5,1)$. For
$n=4$ we have $j\le1$, and for $n=5$ the value $21$ for $j=1$ is less than $22=\N(\PFG(5,2))$. Both statements
follow.
\end{proof}

\subsection{The problem for general graphs}
The problem of \cite{IJDM} concerns all connected graphs with a given number of cycles. We record what our results say
about it.

\begin{lemma}\label{lem:cycles}
A connected graph with cyclomatic number $c$ contains at least $c$ cycles, with equality if and only if it is a
cactus. Consequently, the connected graphs with exactly two cycles are the cacti with two cycles, and the connected
graphs with exactly three cycles are the cacti with three cycles and the bicyclic graphs that are not cacti.
\end{lemma}

\begin{proof}
The cyclomatic number of a connected graph is the sum of the cyclomatic numbers of its blocks, and every cycle lies
in one block. A bridge has cyclomatic number $0$ and no cycle, and a block that is a cycle has cyclomatic number $1$
and one cycle. Let $B$ be a block that is neither an edge nor a cycle, with cyclomatic number $c_B\ge2$. Then $B$ is
$2$-connected, and by Whitney's theorem \cite{Whitney} it is obtained from a cycle by adding $c_B-1$ ears one after
the other, where an ear is a path whose two ends are different vertices of the graph built so far and whose inner
vertices are new. Each ear creates at least two new cycles, because its two ends are joined by two internally
disjoint paths in the $2$-connected graph to which it is added. So $B$ contains at least $1+2(c_B-1)>c_B$ cycles. This proves the first statement. A graph with exactly two cycles has cyclomatic number
at most $2$, and it is a cactus by the first statement (cyclomatic number $1$ would give one cycle). A graph with
exactly three cycles that is not a cactus has cyclomatic number $2$; conversely, a bicyclic graph that is not a cactus
has one block that is a cycle with one ear, and this block contains exactly three cycles (these are the bicyclic
graphs of type~III in \cite[Lemma~3]{BIC}, where the three possible shapes of the two cycles of a bicyclic graph are
described).
\end{proof}

By Lemma~\ref{lem:cycles}, the case $d=2$ of Theorems~\ref{thm:min} and~\ref{thm:max} solves the problem for $d=2$.

\begin{corollary}\label{cor:two}
Let $n\ge5$. Among all connected graphs with $n$ vertices and exactly two cycles, the path with a triangle at each
end, $\BSG(n,2)$, is the unique graph with the fewest connected sets, namely $(n+6)(n-1)/2$, and $\PFG(n,2)$ is the
unique graph with the most connected sets, namely $2^{n-1}+n+1$.
\end{corollary}

For three or more cycles the cacti are no longer the minimisers.

\begin{proposition}\label{prop:beyond}
Let $d\ge3$ and $n\ge2d+1$.
\begin{enumerate}
\item[(a)] There is a connected graph with $n$ vertices and $n-1+d$ edges that has fewer than $\mu(n,d)$ connected
sets.
\item[(b)] There is a connected graph with $n$ vertices and exactly $d$ cycles that has fewer than $\mu(n,d)$
connected sets.
\end{enumerate}
\end{proposition}

\begin{proof}
Let $(W,r)$ be the rooted graph formed by the complete graph $K_4$ minus an edge and a pendant edge at one of its two
vertices of degree two, rooted at the pendant vertex $r$. It has $5$ vertices, $6$ edges and three cycles, and a
direct count gives $h(W)=8$ and $s(W)=14$. The rooted chain $T^2$ also has $5$ vertices and $6$ edges, and
$h(T^2)=10$, $s(T^2)=12$ by Lemma~\ref{lem:window}.

(a) As $d\ge3$, the graph $\BSG(n,d)=T^{\lfloor d/2\rfloor}E^eT^{\lceil d/2\rceil}$ is obtained by gluing the rooted
chain $T^2$ to a rooted graph $F$ (the rest of the chain); $F$ has at least two vertices, because it contains the
$\lfloor d/2\rfloor\ge1$ triangles at the other end. By Lemma~\ref{lem:glue},
$\mu(n,d)=s(F)+12+10\,h(F)$. Gluing $W$ instead of $T^2$ gives a graph with $n$ vertices, $n-1+d$ edges and
\[s(F)+14+8\,h(F)=\mu(n,d)-2\big(h(F)-1\big)<\mu(n,d)\]
connected sets.

(b) The graph constructed in (a) has $d+1$ cycles: the $d-2$ triangles of $F$ and the three cycles of $W$. So for
$d\ge4$ we apply (a) to $d-1$ and obtain a graph with $n$
vertices, exactly $d$ cycles and fewer than $\mu(n,d-1)$ connected sets; and $\mu(n,d-1)<\mu(n,d)$ by
Corollary~\ref{cor:mono}. For $d=3$ we take the bicyclic graph $A_n$ of \cite{BIC}, obtained from $K_4$ minus an edge
by attaching a pendant path at a vertex of degree two: it has three cycles and $(n^2+7n-16)/2$ connected sets
\cite[Lemma~7]{BIC}, which is less than $\mu(n,3)=(n^2+13n-30)/2$.
\end{proof}

As a further illustration of (a), for $d=3$ the complete graph $K_4$ with a pendant path attached at one vertex has
$n+2$ edges (and seven cycles) and only $(n^2+9n-22)/2$ connected sets. The minimisers in the general problem with
$d\ge3$ thus have cycles that share edges. For $d=3$ we can determine them, and the maximisers as well.

We need some notation. For integers $0\le a\le b\le c$ with $b\ge1$, the \emph{theta graph} $\theta(a,b,c)$ consists
of two vertices $x$ and $y$ and of three paths from $x$ to $y$ that have $a$, $b$ and $c$ inner vertices and no
inner vertex in common; it has $a+b+c+2$ vertices. A cycle with one ear is a theta graph, so the blocks with
cyclomatic number $2$ are the theta graphs. Let $A_4=\theta(0,1,1)$ be the complete graph $K_4$ minus an edge. As in
\cite{BIC}, for $n\ge5$ we denote by $A_n$ the graph obtained from $A_4$ by attaching a pendant path with $n-4$ new
vertices at a vertex of degree two (this is the graph used in the proof of Proposition~\ref{prop:beyond}), and by
$B_n$ the graph obtained from $A_4$ by attaching $n-4$ pendant edges at one vertex of degree three. Neither of them
is a cactus, and $\N(A_n)=(n^2+7n-16)/2$ and $\N(B_n)=2^{n-1}+n+2$ \cite[Lemmas~7 and~11]{BIC}.

\begin{theorem}[three cycles]\label{thm:three}
\begin{enumerate}
\item[(a)] Let $n\ge4$. Every connected graph $G$ with $n$ vertices and exactly three cycles satisfies
\[\N(G)\ \ge\ \frac{n^2+7n-16}2,\]
with equality if and only if $G$ is isomorphic to $A_n$.
\item[(b)] Let $n\ge8$. Every connected graph $G$ with $n$ vertices and exactly three cycles satisfies
\[\N(G)\ \le\ 2^{n-1}+n+2,\]
with equality if and only if $G$ is isomorphic to $\PFG(n,3)$ or to $B_n$.
\end{enumerate}
\end{theorem}

\begin{proof}
By Lemma~\ref{lem:cycles}, a connected graph with exactly three cycles is a cactus with three cycles or a bicyclic
graph that is not a cactus.

(b) If $G$ is a cactus with three cycles, then $\N(G)\le2^{n-1}+n+2$ with equality only for $\PFG(n,3)$, by
Theorem~\ref{thm:max}. If $G$ is a bicyclic graph, then $\N(G)\le\N(B_n)=2^{n-1}+n+2$ with equality only for $B_n$, by
\cite[Theorem~15]{BIC}; this is where $n\ge8$ is needed.

(a) If $G$ is a cactus with three cycles, then $n\ge7$ and
$\N(G)\ge\mu(n,3)=(n^2+13n-30)/2>(n^2+7n-16)/2$ by Theorem~\ref{thm:min}. So it remains to consider the set
$\mathcal{X}$ of all bicyclic graphs with $n$ vertices that are not cacti. Let $G$ be a graph in $\mathcal{X}$ with
the fewest connected sets. As in the proof of Lemma~\ref{lem:cycles}, exactly one block $\Theta$ of $G$ is not a
bridge, and $\Theta$ is a theta graph. For $v\in V(\Theta)$, let $Y_v$ be the component that contains $v$ in the graph
obtained from $G$ by deleting the edges of $\Theta$. Then $Y_v$ is a tree, which we root at $v$, and $G$ is obtained
from $\Theta$ by gluing $Y_v$ at $v$ for every vertex $v$ of $\Theta$. If the trees $Y_v$ are replaced by other rooted
trees with the same total number of vertices, the result is again a graph in $\mathcal{X}$.

\emph{Step 1: every $Y_v$ is a path rooted at one of its ends.} Let $r=|Y_v|$ and let $F=G-(V(Y_v)\setminus\{v\})$,
rooted at $v$, so that $G$ is obtained by gluing $Y_v$ and $F$ at their roots, and $h(F)\ge2$. By
Lemma~\ref{lem:glue},
\[\N(G)=s(F)+\N(Y_v)+\big(h(F)-1\big)\,h(Y_v).\]
Two facts about trees are known: among the trees with $r$ vertices, the path is the only one with the fewest
connected sets \cite{SW1}; and the number of connected sets of a rooted tree that contain the root is at least the
order of the tree, with equality if and only if the tree is a path rooted at one of its ends
\cite[Lemma~8]{IJDM}. So $\N(Y_v)\ge\binom{r+1}2$ and $h(Y_v)\ge r$, and replacing $Y_v$ by a path with $r$
vertices, rooted at an end, would lower $\N$ unless $Y_v$ is such a path already.

\emph{Step 2: at most one of the trees $Y_v$ has more than one vertex.} Suppose that $Y_u$ and $Y_v$, with
$u\ne v$, have $p\ge2$ and $q\ge2$ vertices; by Step~1 they are paths with ends $u$ and $v$, respectively. Let $H_0=G-(V(Y_u)\setminus\{u\})-(V(Y_v)\setminus\{v\})$, let
$H=G-(V(Y_u)\setminus\{u\})$ be the union of $H_0$ and $Y_v$, and let $z$ be the end of $Y_v$ other than $v$. The
graph $G$ is obtained by gluing $Y_u$ to $H$ at $u$; let $G'$ be obtained by gluing $Y_u$ to $H$ at $z$ instead
(Figure~\ref{fig:merge}).

\begin{figure}[ht]
\centering
\begin{tikzpicture}[scale=0.9, v/.style={circle,draw,fill=white,inner sep=1.5pt}, blob/.style={draw,fill=gray!15,rounded corners=6pt}]
\draw[blob] (0,-0.55) rectangle (1.8,0.55); \node at (0.9,0) {$H_0$};
\draw (-1.6,0)--(0,0); \draw (1.8,0)--(3.4,0);
\node[v] at (0,0) {}; \node[v] at (-0.8,0) {}; \node[v] at (-1.6,0) {};
\node[v] at (1.8,0) {}; \node[v] at (2.6,0) {}; \node[v] at (3.4,0) {};
\node at (0.05,-0.85) {\footnotesize $u$}; \node at (1.75,-0.85) {\footnotesize $v$};
\node at (3.4,-0.4) {\footnotesize $z$};
\node at (-0.95,0.4) {\footnotesize $Y_u$}; \node at (2.75,0.4) {\footnotesize $Y_v$};
\node at (0.9,-1.45) {$G$};
\draw[->,thick] (4.1,0)--(4.9,0);
\begin{scope}[xshift=5.6cm]
\draw[blob] (0,-0.55) rectangle (1.8,0.55); \node at (0.9,0) {$H_0$};
\draw (1.8,0)--(5.0,0);
\node[v] at (0,0) {}; \node[v] at (1.8,0) {}; \node[v] at (2.6,0) {}; \node[v] at (3.4,0) {};
\node[v] at (4.2,0) {}; \node[v] at (5.0,0) {};
\node at (0.05,-0.85) {\footnotesize $u$}; \node at (1.75,-0.85) {\footnotesize $v$};
\node at (3.4,-0.4) {\footnotesize $z$};
\node at (2.75,0.4) {\footnotesize $Y_v$}; \node at (4.25,0.4) {\footnotesize $Y_u$};
\node at (2.5,-1.45) {$G'$};
\end{scope}
\end{tikzpicture}
\caption{Step~2 in the proof of Theorem~\ref{thm:three}: the pendant path $Y_u$ is moved from $u$ to the end $z$ of
the pendant path $Y_v$ (drawn for $p=q=3$). The graph $H_0$ contains the theta graph $\Theta$.}
\label{fig:merge}
\end{figure}
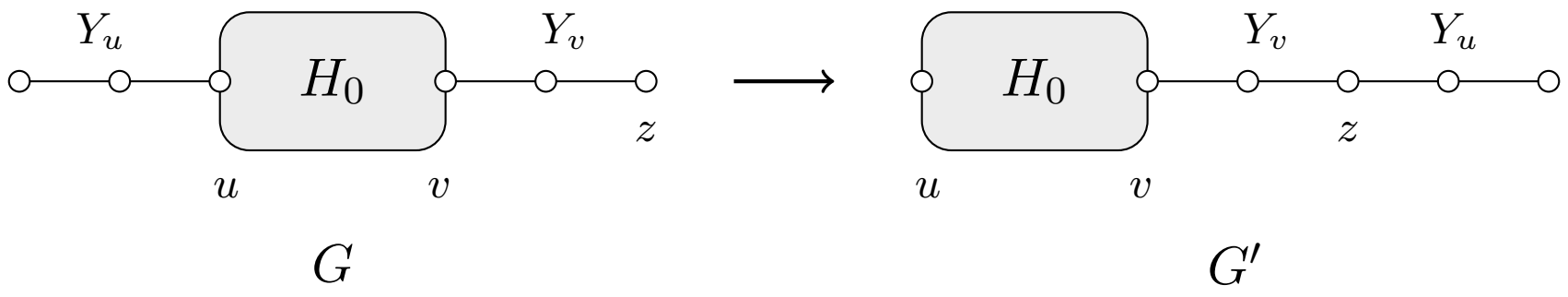

A connected set of $H$ that contains $z$ consists of $z$ and the $i$ vertices of $Y_v-z$ nearest to $z$ for some
$0\le i\le q-2$, or it is the union of $V(Y_v)$ and a connected set of $H_0$ containing $v$. A connected set of $H$
that contains $u$ is a connected set of $H_0$ containing $u$, or it is the union of a connected set of $H_0$
containing $u$ and $v$ and the $i$ vertices of $Y_v-v$ nearest to $v$, for some $1\le i\le q-1$. So
$\N(H)_z=q-1+\N(H_0)_v$ and
$\N(H)_u=\N(H_0)_u+(q-1)\,\N(H_0)_{u,v}$, and Lemma~\ref{lem:rehang} gives
\[\N(G)-\N(G')=(p-1)\Big(\N(H_0)_u-\N(H_0)_v+(q-1)\big(\N(H_0)_{u,v}-1\big)\Big).\]
In the same way, the graph $G''$ obtained from $G$ by moving $Y_v$ from $v$ to the end of $Y_u$ other than $u$
satisfies
\[\N(G)-\N(G'')=(q-1)\Big(\N(H_0)_v-\N(H_0)_u+(p-1)\big(\N(H_0)_{u,v}-1\big)\Big).\]
Now $\N(H_0)_{u,v}\ge2$: the set $V(H_0)$ and the vertex set of a shortest path from $u$ to $v$ in $H_0$ are connected
sets containing $u$ and $v$, and they are different, because a shortest path is an induced path and $H_0$ contains a
cycle. Hence the two expressions in large brackets have a positive sum, so one of them is positive, and $G'$ or $G''$
has fewer connected sets than $G$. Both graphs belong to $\mathcal{X}$, a contradiction.

\emph{Step 3: the graph $G$ is isomorphic to $A_n$.} By Steps~1 and~2, $G$ is obtained from
$\Theta=\theta(a,b,c)$ by gluing a path with $m+1$ vertices, rooted at an end, at some vertex $v$ of $\Theta$, where
$k=|\Theta|=a+b+c+2$ and $m=n-k\ge0$. By Lemma~\ref{lem:glue},
\[\N(G)=\N(\Theta)-\N(\Theta)_v+\binom{m+1}2+(m+1)\,\N(\Theta)_v=\N(\Theta)+\binom{m+1}2+m\,\N(\Theta)_v .\]
Put $\nu(j)=(j^2+7j-16)/2$, so that $\N(A_j)=\nu(j)$. As $\nu(k+m)=\nu(k)+\binom{m+1}2+m(k+3)$, we obtain
\begin{equation}\label{eq:three}
\N(G)-\nu(n)=\big(\N(\Theta)-\nu(k)\big)+m\,\big(\N(\Theta)_v-(k+3)\big).
\end{equation}
The last term is nonnegative, since every vertex of a bicyclic graph with $k$ vertices lies in at least $k+3$
connected sets \cite[Proposition~8]{BIC}. For the first term we count the connected sets of $\theta(a,b,c)$. Put
$\tau(\ell)=\binom{\ell+1}2$ and $\sigma=a+b+c$. A connected set $S$ that contains neither $x$ nor $y$ is a set of
consecutive inner vertices of one of the three paths, which gives $\tau(a)+\tau(b)+\tau(c)$ sets. If $S$ contains $x$
but not $y$, it consists of $x$ and, on each of the three paths, of the $i$ inner vertices nearest to $x$ for some
$i\ge0$; this gives $(a+1)(b+1)(c+1)$ sets, and as many sets contain $y$ but not $x$. If $S$ contains $x$ and $y$,
then on a path with $\ell$ inner vertices it contains either all inner vertices, or the $i$ inner vertices nearest to
$x$ and the $j$ inner vertices nearest to $y$ for some $i,j\ge0$ with $i+j\le\ell-1$; these are $1+\tau(\ell)$
possibilities, and $S$ is connected if and only if it contains all inner vertices of at least one of the three
paths. Altogether, using $2\tau(\ell)=\ell^2+\ell$,
\begin{align*}
\N(\theta(a,b,c))&=\tau(a)+\tau(b)+\tau(c)+2(a+1)(b+1)(c+1)\\
&\quad+\big(1+\tau(a)\big)\big(1+\tau(b)\big)\big(1+\tau(c)\big)-\tau(a)\tau(b)\tau(c)\\
&=\sigma^2+3\sigma+3+2abc+\tau(a)\tau(b)+\tau(a)\tau(c)+\tau(b)\tau(c).
\end{align*}
Since $k=\sigma+2$ and $\nu(\sigma+2)=(\sigma^2+11\sigma+2)/2$, this yields
\[\N(\Theta)-\nu(k)=\frac{(\sigma-1)(\sigma-4)}2+2abc+\tau(a)\tau(b)+\tau(a)\tau(c)+\tau(b)\tau(c).\]
For $\sigma\ge4$ the right-hand side is at least $\tau(b)\tau(c)\ge1$; for $\sigma=3$ it equals $2$ if
$\Theta=\theta(0,1,2)$ and $4$ if $\Theta=\theta(1,1,1)$; and for $\sigma=2$, that is for $\Theta=A_4$, it is $0$.
Hence $\N(G)>\nu(n)$ if $k\ge5$. Let $k=4$, so $\Theta=A_4$. A vertex of degree two of $A_4$ lies in $7$ connected
sets and a vertex of degree three in $8$, so by \eqref{eq:three} we have $\N(G)=\nu(n)$ if $m=0$ or $v$ has degree
two, that is, if $G$ is isomorphic to $A_n$, and $\N(G)=\nu(n)+m>\nu(n)$ otherwise. Since $A_n$ belongs to
$\mathcal{X}$ and $G$ has the fewest connected sets in $\mathcal{X}$, it follows that $G$ is isomorphic to $A_n$.
So the minimum of $\N$ over $\mathcal{X}$ is $\nu(n)$, it is attained only by the graphs isomorphic to $A_n$, and
every other graph in $\mathcal{X}$ has more than $\nu(n)$ connected sets.
\end{proof}

\begin{remark}\label{rem:smallthree}
Theorem~\ref{thm:three}(b) does not cover $n\le7$: the bound $2^{n-1}+n+2$ fails for $n=5$ and $n=6$, and for $n=7$
it holds with a third extremal graph. A computer search over the cacti with three cycles and the bicyclic graphs that
are not cacti, which by Lemma~\ref{lem:cycles} are all the connected graphs with exactly three cycles, shows that for
$n=4,5,6,7$ the largest number of connected sets is $14$, $26$, $42$ and $73$, respectively
(Section~\ref{sec:computer}). It is attained only by $A_4$ for $n=4$, and only by the complete bipartite graph
$K_{2,3}=\theta(1,1,1)$ for $n=5$; by exactly two graphs for $n=6$, namely $\theta(1,1,2)$ and $K_{2,3}$ with a
pendant edge at a vertex of degree three; and by exactly three graphs for $n=7$, namely $\PFG(7,3)$, $B_7$, and
$K_{2,3}$ with two pendant edges at the same vertex of degree three. The bicyclic graphs with at most seven vertices
are also discussed in \cite[Section~4]{BIC}.
\end{remark}

Corollary~\ref{cor:two}, Theorem~\ref{thm:three} and Remark~\ref{rem:smallthree} determine the extremal graphs among
the connected graphs with exactly $d$ cycles for $d=2$ and $d=3$, the two values of $d$ that are mentioned in the
problem of \cite{IJDM} (for $d=3$ and $n\le7$ the maximisers were found by computer). For $d=3$ the minimiser $A_n$
is not a cactus, while for $n\ge8$ one of the two maximisers is a cactus.

\subsection{Open problems}
We list some natural questions.
\begin{enumerate}
\item Determine the connected graphs with $n$ vertices and exactly $d$ cycles that have the fewest, and the most,
connected sets, for $d\ge4$; and the same for the connected graphs with $n$ vertices and $n-1+d$ edges, for $d\ge3$.
\item Determine the second smallest and the second largest value of $\N$ on $\C_{n,d}$, and the graphs attaining them.
\item Solve the analogous problems for other classes of graphs with a tree-like structure, for instance for the block
graphs with a given number of blocks, which were studied for the number of subtrees in \cite{LXZWW}, or for the cacti
all of whose cycles have a prescribed length.
\end{enumerate}

\subsection{Computer verification}\label{sec:computer}
The statements of this paper were first found by computer experiments, and the final statements were checked by
computer. We generated all cacti with at most $14$ vertices, by adding one block at a time and removing duplicates
with an exact canonical form; the numbers of cacti with $1,\dots,14$ vertices, namely
$1,1,2,4,9,23,63,188,596,1979,6804,24118,87379,322652$, agree with \cite{OEIS} (in total $443\,819$ graphs). For each
of the $55$ pairs $(n,d)$ with $2\le n\le14$, the minimum of $\N$ is $\mu(n,d)$ and $\BSG(n,d)$ is the only minimiser,
and the maximum and the maximisers are as stated in Theorem~\ref{thm:max}. A second computation, which does not list
graphs but computes the pairs $(h,s)$ of rooted cacti that are not dominated by other pairs, confirmed the value of the
minimum for all $n\le34$ among the cacti all of whose cycles are triangles (which is enough by Lemma~\ref{lem:tri}).
The identities and inequalities used in Lemmas~\ref{lem:tri} to~\ref{lem:straight} and in this section were also
tested numerically; for example, the inequalities in the proof of Lemma~\ref{lem:straight} were checked for all
chains $A$ with at most $14$ blocks. For Theorem~\ref{thm:three} and Remark~\ref{rem:smallthree} we generated all
bicyclic graphs with at most $10$ vertices that are not cacti, as theta graphs with trees attached, and, as an
independent test of this list, all connected graphs with $n+1$ edges for $n\le7$; the cacti with three cycles are
contained in the list of all cacti described above.

\section*{Acknowledgements}
A.~A.~V.~Dossou-Olory first looked at this problem during his visit to the Beijing Institute of Mathematical Sciences
and Applications (BIMSA), China, in April and May 2026.

\section*{Statements and Declarations}

\textbf{Use of AI.} The problem, the direction of this investigation and all decisions on the content of the paper are
the authors' own; the problem goes back to a question posed in \cite{IJDM}, and the approach continues the methods of
the earlier papers on this topic. Most of the proof techniques were known to the authors before any AI tool was used:
in particular, the argument for the maximal cacti in Section~\ref{sec:max}, the expected shape of the minimal cacti,
and the reductions of Lemmas~\ref{lem:tri} and~\ref{lem:two} were obtained without the help of AI. A long interest of
the \AIauthor\ author in AI and technology steers the research presented here. AI tools were then used to assist the
authors: with developing and checking the remaining proof strategies and mathematical arguments, with designing and
running the computer searches, and with drafting the text. The authors have reviewed the results and take full
responsibility for the content of the paper.

\textbf{Competing interests.} The authors declare that they have no competing interests.

\textbf{Data availability.} The scripts and the data of the computations described in Section~\ref{sec:computer} are
available from the authors on request.

\textbf{Funding.} The authors received no funding for this work.

\end{document}